\documentclass[11pt]{article}

\usepackage[a4paper,margin=1in]{geometry}
\usepackage{amsfonts,amsmath,amssymb,amsthm,mathtools}
\numberwithin{equation}{section}
\usepackage[dvipsnames]{xcolor}
\usepackage{microtype}
\usepackage[style=numeric,backend=bibtex,sorting=nyt,sortcites=true,maxbibnames=99]{biblatex}
\AtEveryBibitem{\ifkeyword{green-revision}{\color{ForestGreen}}{}}
\AtBeginBibliography{\small\setlength{\emergencystretch}{2em}}
\usepackage[hidelinks]{hyperref}
\usepackage[capitalise]{cleveref}
\usepackage[normalem]{ulem} %crossed out text \sout
\newtheorem{theorem}{Theorem}[section]
\newtheorem{corollary}[theorem]{Corollary}
\newtheorem{lemma}[theorem]{Lemma}
\theoremstyle{definition}

\newtheorem{assumption}[theorem]{Assumption}
\newtheorem{example}[theorem]{Example}
\theoremstyle{remark}
\newtheorem{remark}[theorem]{Remark}

\newcommand{\E}{\mathbb{E}}
\newcommand{\R}{\mathbb{R}}
\newcommand{\W}{\mathcal{W}}
\newcommand{\AW}{\mathcal{AW}}

\newcommand{\ABW}{\mathrm{ABW}}

\DeclareMathOperator{\tr}{tr}
\DeclareMathOperator{\Law}{Law}

\title{Sensitivity of Multistage Optimization\\ in the Adapted Bures--Wasserstein Space}

\author{Beatrice Acciaio\thanks{Department of Mathematics, ETH Z\"{u}rich, Switzerland. \emph{beatrice.acciaio@math.ethz.ch}}, Daniel Bartl\thanks{Department of Mathematics, Department of Statistics and Data Science, National University of Singapore, Singapore. \emph{bartld@nus.edu.sg}}, Annemarie Grass, Songyan Hou, Gudmund Pammer\thanks{Department of Mathematics, TU Graz, Austria. \emph{gudmund.pammer@tugraz.at}}}
\date{}

\begin{document}
\maketitle

\begin{abstract}
We study the sensitivity of multiperiod stochastic optimization and optimal stopping problems to small perturbations of the underlying probabilistic model. In many applications, such perturbations should preserve structural properties of the reference model. For Gaussian processes in finite discrete time, endowed with the adapted Wasserstein distance, we derive explicit first-order expansions of the corresponding optimal values.

Our analysis builds on the recently established geometry of the adapted Bures–Wasserstein space \cite{AcciaioBartlGrassHouPammer2026}. The proof also employs a probabilistic compactification via randomized controls and stopping times, allowing us to circumvent the restrictive uniqueness assumptions on optimal controls imposed in earlier works.
\end{abstract}

\section{Introduction}

Stochastic optimization plays a central role in mathematical finance,
operations research, economics, and control.
In a generic formulation, a
decision maker chooses a parameter $\theta\in\Theta$ so as to  solve
\begin{equation*}
    w(\mu):=\inf_{\theta\in\Theta}\E_{\mu}\big[\ell(X,\theta)\big],
\end{equation*}
where $\mu$ is the law of the uncertain input $X$, $\Theta$ is the set of
admissible deterministic decisions, and $\ell$ is a loss function.
Since
$\mu$ is only a model, it may be misspecified because of imperfect
calibration, simplifying assumptions, or omitted features.
It is therefore
important to understand how $w(\mu)$ changes under perturbations of the
underlying law.
Measuring such perturbations by a Wasserstein distance
$\W_p$ has become a standard approach in robust finance and distributionally
robust optimization (DRO); see
\cite{PflugWozabal2007,MohajerinEsfahaniKuhn2018,BlanchetMurthy2019,
KuhnEtAl2019,bartl2021sensitivity,OblojWiesel2021} for a small selection of related literature.
The choice of the  Wasserstein distance appears particularly attractive because such a distance
applies to both discrete and continuous measures and, more importantly,
naturally lifts the geometry of the underlying state space to the space of
probability measures.
The  geometric structure of the latter often yields tractable
small-radius expansions of the form
\begin{equation}\label{eq:intro-static-expansion}
    \sup_{\nu:\,\W_p(\mu,\nu)\leq r}w(\nu)
    =w(\mu)+r\,\Gamma(\mu)+o(r),
\end{equation}
where $\Gamma(\mu)$ quantifies the local model sensitivity and
identifies the most adverse infinitesimal perturbations:  smaller values
of $\Gamma (\mu)$ indicate greater local robustness of the optimization
problem at $\mu$, while larger values indicate greater sensitivity.
Importantly, $\Gamma (\mu)$ often has an explicit, interpretable form.
Expansions of this kind are by now well understood for optimization problems with deterministic parameter sets $\Theta$; see, among others,
\cite{BlanchetMurthy2019,bartl2021sensitivity,OblojWiesel2021,
NendelSgarabottolo2026,GaoChenKleywegt2024}.

The situation changes fundamentally when $X=(X_t)_{t=1}^T$ is a stochastic
process and one considers stochastic control problems, such as optimal
stopping, dynamic portfolio optimization, hedging, or utility maximization.
In this setting, actions are no longer deterministic: a predictable control
$a=(a_t)_{t=1}^T\in\mathcal{A}$ may depend on $X$ in a non-anticipative way, and the
problem takes the form
\[
    v(\mu):=\inf_{a\in\mathcal{A}}\E_\mu\!\left[
        \ell\bigl(X,a(X)\bigr)
    \right].
\]
As a result,  $v(\cdot)$ depends not only on the distribution of the full path of $X$, but
also on how information is revealed over time.
The ordinary Wasserstein distance
neglects this distinction: it treats a path as a single vector and allows
couplings to use future observations when matching present states.
Indeed,
Wasserstein convergence -- and, more generally, topologies similar to weak
convergence -- is too weak to ensure continuity of $v(\cdot)$, even for simple
optimal stopping problems; see
\cite{Aldous1981,BackhoffBartlBeiglbockWiesel2022,ReppenSoner2023}.
This observation goes back to Aldous \cite{Aldous1981}, who introduced
extended weak convergence to track the evolution of conditional laws and
thereby capture the information available to a decision maker over time.
Subsequently, several information-sensitive topologies were introduced; see, e.g., 
\cite{HooverKeisler1984,Hellwig1996,PflugPichler2012,
BonnierLiuOberhauser2023,Ruschendorf1985,Lassalle2018,BionNadalTalay2019}.
In finite discrete time, it was shown in \cite{BackhoffBartlBeiglbockEder2020b} that these topologies coincide and can be understood systematically
through adapted optimal transport.
This is a variant of optimal transport in
which transport plans are required to be bicausal:
\begin{equation*}
    \AW_p^p(\mu,\nu)
    :=\inf_{\pi\in\operatorname{Cpl}_{\rm bc}(\mu,\nu)}
      \E_{\pi}\!\Big[\sum_{t=1}^T|X_t-Y_t|^p\Big],
\end{equation*}
where $\operatorname{Cpl}_{\rm bc}(\mu,\nu)$ denotes the set of bicausal
couplings, the Kantorovich relaxation of bi-adapted transport maps; see Section \ref{sec:aw_sens} for more details.
We refer
to \cite{BackhoffBeiglbockLinZalashko2017,PflugPichler2012} for the
causal-transport formulation, and to
\cite{BackhoffBartlBeiglbockEder2020a,BackhoffBartlBeiglbockEder2020b,
BackhoffBartlBeiglbockWiesel2022} for stability properties and topological
foundations.
It is then natural to ask whether the expansion in \eqref{eq:intro-static-expansion} has an
analogue for stochastic processes under the adapted Wasserstein distance.
The corresponding theory is much less developed, with the first results in
this direction established by Bartl and Wiesel \cite{BartlWiesel2023}, Jiang and Ob{\l}{\'o}j \cite{JiangObloj2024}, and  Sauldubois and Touzi \cite{SaulduboisTouzi2024}.

The aim of the present work is to advance the theory of sensitivity analysis for stochastic optimization problems  involving stochastic controls  in two directions.
First, \cite{BartlWiesel2023} assumes that the original problem $v(\mu)$ has a unique optimizer.
On the other hand, it is of interest to allow for more optimizers, as
when several controls are optimal for the reference model, sensitivity precisely identifies those least exposed to local model uncertainty (see \cite{bartl2021sensitivity} for background in the static case when actions are deterministic).  
Second, a fully nonparametric adapted Wasserstein ball permits
perturbations of the law of the stochastic process in every direction in the space of process laws, whereas in many
applications one has meaningful structural information that should be
preserved.
In this work, we resolve both issues when perturbations are restricted to Gaussian processes. Importantly, our analysis also provides a blueprint for
systematically approaching both matters.

We begin by explaining the second contribution: obtaining refined sensitivities when restricting to a class of processes.
Here it turns out to be essential to understand the fine local geometry of $(\mathcal S,\AW_2)$, where $\mathcal{S}$ is the subspace of stochastic processes one is working with.
We consider \(p=2\) here since, as in the Euclidean setting, this is the natural choice for developing a local geometric theory (especially as we are restricting the attention to Gaussian distributions). Doing so, however, is substantially more involved in the adapted Wasserstein setting than in the classical one.
Recently, two complementary approaches have emerged: 
A general theory (see
\cite{pinzi2025totally,beiglbock2025brenier}) which currently is not sufficiently tractable for purposes like the ones intended here; and, at the other end of the spectrum, an explicit theory for Gaussian processes, see
\cite{GunasingamWong2025,AcciaioHouPammer2025,
AcciaioBartlGrassHouPammer2026}.
We work in the latter setting, while expecting the analysis to extend to more general classes once a tractable geometric theory is available.

To state informal versions of our results, consider $(G_t)_{t=1}^T$, where $G_t\sim\mathcal N(0,\mathrm I_d)$ are independent standard $d$-dimensional Gaussian vectors.
A centered Gaussian process $X=(X_1,\ldots,X_T)$ can then be represented as $X=LG$, where
$L=(L_{t,s})_{s,t=1}^T$ is a block lower-triangular matrix with $d\times d$ blocks; equivalently, $X_t=\sum_{s\leq t}L_{t,s}G_s$ for all $t$.
For such a process, set
\[
v(L):=\inf_{a\in\mathcal{A}}\E\big[\ell(LG,a(LG))\big],
\]
where $a(LG)$ is predictable with respect to the natural filtration of $LG$.
The geometry of Gaussian processes endowed with $\AW_2$ was recently
established by Acciaio, Bartl, Grass, Hou, and Pammer~\cite{AcciaioBartlGrassHouPammer2026}, building on work by Gunasingam and Wong~\cite{GunasingamWong2025} and Acciaio, Hou, and Pammer~\cite{AcciaioHouPammer2025}.
In particular, its geodesics and tangent cones were characterized explicitly.

Using these geometric descriptions, the first main result of this work (Theorem~\ref{thm:sensitivity_opt_matrix}) is the derivation of the following first-order expansion, for $L$ invertible:
\begin{equation*}
    \sup_{\substack{M:\;
        \AW_2(L,M)\leq r}}
        v(M)
    =v(L)+r\,\Gamma_{\rm ABW} (L)+o(r),
\end{equation*}
as $r\downarrow0$, where we use $\AW_2(L,M)$ as
shorthand for the adapted Wasserstein distance between $X=LG$ and $Y=MG$.
Crucially, no assumption about the uniqueness of optimizers for $v(L)$ is imposed.
Moreover,
the sensitivity coefficient
$\Gamma_{\rm ABW}(L)$ can be computed explicitly via
\begin{equation}\label{eq:intro.stoping}
 \Gamma_{\rm ABW}(L)
 =\min_{a\in\mathcal A^*(L)}
 \left(\sum_{t=1}^T\sum_{s=1}^t
 \big\|\E[\partial_{x_t}\ell(LG,a(LG))G_s^\top]\big\|_{\rm F}^2
 \right)^{1/2},
\end{equation}
where $\mathcal A^*(L)\subseteq \mathcal{A}$ is the set of optimal controls for $v(L)$, $\partial_{x_t}\ell$ is the spatial gradient at time $t$, and $\|\cdot\|_{\rm F}$ denotes the Frobenius norm.
The formula holds in arbitrary state dimension $d$, and the minimum is attained.
The interpretation of \eqref{eq:intro.stoping} is straightforward. If the baseline problem $v(L)$
has several optimal controls, the minimum selects one with the
smallest worst-case first-order exposure, calculated under the baseline Gaussian process $X=LG$.
In particular, the decision maker is advised to choose among all the optimizers for $v(L)$ a minimizer of the right-hand side of \eqref{eq:intro.stoping} to reduce her first-order exposure to model misspecification.

The analogous principle applies to optimal stopping; see Section~\ref{sec:stopping}.
Moreover, the results are stated here for zero mean Gaussian processes for simplicity but trivially extend to the case of general means, see Section \ref{sec:mean}.

\subsection*{Related literature}
In a discrete-time framework, in addition to the closely related works
\cite{BartlWiesel2023,JiangObloj2024} discussed above, the works \cite{SaulduboisTouzi2024,Sauldubois2026StaticHedging} study sensitivity
and hedging under martingale and marginal constraints, while  \cite{Sauldubois2026HigherOrder} develops higher-order expansions under
Wasserstein and adapted Wasserstein perturbations.
For a related adapted $(p,\infty)$-Wasserstein distance, see \cite{MirmominovWiesel2024}.
In a continuous-time framework,
\cite{CompointSaulduboisTouzi2026,BartlNeufeldPark2023} consider SDE models with uncertainty in the drift and/or diffusion
coefficients and characterize the resulting sensitivities, often through
BSDEs.

In continuous time, the Wasserstein and parameter-based approaches
may be closely related through martingale representation; see Section~4.3 of
\cite{JiangObloj2024} for a detailed discussion.
It would be
interesting, in light of recent developments in continuous-time Brownian
adapted transport \cite{JiangLim2025,ContLim2024}, to determine precisely when
and to what extent the two approaches coincide.
For stability of continuous-time causal transport, see \cite{JiangLim2026}.
We also mention
\cite{HerrmannMuhleKarbeSeifried2017,HerrmannMuhleKarbe2017}, who obtain
small-uncertainty expansions for option pricing and hedging in parametric SDE
settings.
For robustness to model misspecification in stochastic control, see
\cite{YukselLinder2012,KaraYuksel2019,KaraYuksel2020,ZhouSongYuksel2026}, and for first-order sensitivity to changes in transition probabilities, see \cite{KernSimrothZaehle2020}.

Finally, restricting ambiguity sets to Gaussian laws is well established in
static Wasserstein DRO, where controls are deterministic.
The classical formula for the $2$-Wasserstein distance
between Gaussian measures identifies the covariance component with the Bures--Wasserstein metric \cite{Gelbrich1990,Takatsu2011}, and this structure
has been exploited to obtain tractable robust estimators and filters; see, for
example, \cite{ShafieezadehEtAl2018,NguyenKuhnEsfahani2022}.  

\section{Setting}
\label{sec:setting}

We start by introducing the necessary notation.
Fix $d,T\in\mathbb N$.
To use the geometry of the adapted Bures--Wasserstein space, we work with the quadratic adapted Wasserstein distance.
Let $\mathcal P_2(\R^{dT})$ denote the probability measures on the path space $\R^{dT}=(\R^d)^T$ with finite second moment.
The coordinate process is $X=(X_t)_{t=1}^T$, with natural filtration $\mathcal F_t^X=\sigma(X_1,\ldots,X_t)$ and trivial $\mathcal F_0^X$.
On a product of two path spaces, $X$ and $Y$ denote the coordinate processes and $\mathcal F_t^{X,Y}=\sigma(X_s,Y_s:s\le t)$. 
For $x = (x_t)_{t = 1}^T \in\R^{dT}$ and  $1\leq s\leq t\leq T$, we use the shortening $x_{s:t}=(x_s,\ldots,x_t)$.
We write $|\cdot|$ for the Euclidean norm.

\subsection{Controls and stochastic optimization}

Let $E=E_1\times\cdots\times E_T$ be a compact metric space in which the control process takes its values.
A predictable control is a Borel map $a:\R^{dT}\to E$ such that $a_t(x)$ depends only on $x_{1:t-1}$;  in particular, $a_1$ is constant.
Write
\begin{equation}\label{eq:predictable_controls}
 \mathcal A:=\left\{a:\R^{dT}\to E\ :a\text{ is predictable} \right\}.
\end{equation}
For a loss function $\ell:\R^{dT}\times E\to\R$, consider the stochastic control problem
\begin{equation}\label{eq:multi_period_opt}
 v(\mu):=\inf_{a\in\mathcal A}\E_\mu[\ell(X,a(X))].
\end{equation}
We use $\nabla_x\ell(x,a)$ for the gradient with respect to the path
$x=(x_1,\ldots,x_T)$, keeping $a$ fixed, and
$\partial_{x_t}\ell\in\R^d$ for its $t$-th block.

\subsection{The adapted Wasserstein distance}
\label{sec:aw_sens}

The usual Wasserstein distance does not account for the information available when decisions are made, and $\mu\mapsto v(\mu)$ need not be continuous in this distance.
The adapted Wasserstein distance addresses this issue by restricting the admissible couplings.
We briefly recall its definition and refer to \cite{PflugPichler2012,BackhoffBeiglbockLinZalashko2017} for further details.
We write $\operatorname{Cpl}(\mu,\nu)$ for the set of all couplings (that is, probability measures on $\R^{dT}\times\R^{dT}$ with first marginal $\mu$ and second marginal $\nu$), and call a coupling $\pi$ \emph{bicausal} if, for $t=1,\ldots,T-1$,
\begin{align*}
 \operatorname{Law}_\pi(Y_{1:t}\mid X)
 &=\operatorname{Law}_\pi(Y_{1:t}\mid X_{1:t}),\\
 \operatorname{Law}_\pi(X_{1:t}\mid Y)
 &=\operatorname{Law}_\pi(X_{1:t}\mid Y_{1:t}).
\end{align*}
Writing $\operatorname{Cpl}_{\rm bc}(\mu,\nu)$ for these couplings, define the adapted Wasserstein-$2$ distance $\AW_2$ via
\begin{equation*}
 \AW_2^2(\mu,\nu)
 :=\inf_{\pi\in\operatorname{Cpl}_{\rm bc}(\mu,\nu)}
      \E_\pi\!\left[\sum_{t=1}^T|X_t-Y_t|^{2}\right].
\end{equation*}
In particular, ${\AW_2}\ge{\W_2}$, where ${\W_2}$ uses the same path cost without the bicausality constraint.
Under suitable continuity and growth conditions on the loss function $\ell$, stochastic optimization values are continuous, or locally Lipschitz continuous, in ${\AW_2}$; see \cite{PflugPichler2012,BackhoffBartlBeiglbockEder2020a,BackhoffBartlBeiglbockWiesel2022}.
More generally, ${\AW_2}$ plays the role of the Wasserstein distance for stochastic processes, incorporating their flow of information; see \cite{BartlBeiglbockPammer2026,BackhoffBartlBeiglbockEder2020b,BartlBeiglbockPammerSchrottZhang2025}.
In particular, one can study the sensitivity of multiperiod optimization problems with respect to ${\AW_2}$, in analogy with static Wasserstein sensitivity results; see \cite{bartl2021sensitivity,OblojWiesel2021,GaoChenKleywegt2024,NendelSgarabottolo2026}.
For example, under suitable regularity, growth and convexity assumptions on $\ell$ and -- crucially -- uniqueness of the optimal control $a^*$, one obtains 
\[
 \sup_{\nu: {\AW_2}(\mu,\nu)\le r}v(\nu)
 =v(\mu)+r\Gamma_{{\AW_2}}(\mu)+o(r),
\]
{where}
\begin{equation}\label{eq.sens.aw}
 \Gamma_{{\AW_2}}(\mu)
 =\left(\sum_{t=1}^T\E_\mu\!\left[
  \left|\E_\mu\!\left[
\partial_{x_t}\ell(X,a^*(X))\mid\mathcal F_t^X
  \right]\right|^{2}\right]\right)^{1/2};
\end{equation}
see \cite{BartlWiesel2023}.
This explicit formula has two limitations that motivate our approach.
First, requiring a unique optimizer is restrictive, especially as sensitivity can be used to select a more robust control among several optimizers.
Second, the coefficient \eqref{eq.sens.aw} allows perturbations in all directions of process laws.
If some model structure is regarded as reliable, one may instead restrict perturbations to a corresponding class of processes.
We consider Gaussian processes, whose adapted Wasserstein geometry admits an explicit description.
However, this should be seen as the starting point of a general theory.

\subsection{Gaussian processes and adapted Bures--Wasserstein geometry}
\label{sec:abw_sens}

Following our previous work \cite{AcciaioBartlGrassHouPammer2026}, we consider Gaussian processes equipped with a fixed Gaussian innovation filtration.
This enlargement is natural, as it is precisely the $\AW_2$-closure of Gaussian processes equipped with their natural filtrations.
Let $G_1,\ldots,G_T$ be independent standard Gaussian random vectors in $\R^d$, and set $G=(G_t)_{t=1}^T$ and $\mathcal G_t=\sigma(G_1,\ldots,G_t)$.
Denote by $\mathbf L$ the block lower triangular $dT\times dT$ matrices and by $\mathbf O$ the block diagonal orthogonal matrices, always with $d\times d$ blocks.
The block structure of $L\in\mathbf L$ and $O\in\mathbf O$ is illustrated schematically by
\[
 L=\begin{pmatrix}
 L_{1,1}&0&0\\
 \vdots&\ddots&0\\
 L_{T,1}&\cdots&L_{T,T}
 \end{pmatrix},\qquad
 O=\operatorname{diag}(O_1,\ldots,O_T),
\]
where $L_{t,s},O_t\in\R^{d\times d}$ and $O_t^\top O_t=I_d$.
For $L\in\mathbf L$, the process $X=LG$ is centered Gaussian and is endowed with $(\mathcal G_t)_{t=1}^T$.
Every centered nondegenerate Gaussian law has such a representation \cite{AcciaioBartlGrassHouPammer2026}, and its covariance is $\Sigma_L=LL^\top$.
When $L$ is invertible, its Gaussian filtration agrees with its natural filtration: $\mathcal F_t^{LG}=\mathcal G_t$. Moreover, in this case, its covariance $LL^\top$ determines $L$ up to right multiplication by $O\in\mathbf O$: if $LL^\top=MM^\top$, then $L^{-1}M$ is both block lower triangular and orthogonal, hence block diagonal.
Choosing the usual lower triangular Cholesky factor with positive diagonal selects a unique representative.

Define the adapted Bures--Wasserstein distance for invertible $L,M\in \bf L$ by setting 
\[ d_{\ABW}(L,M)= \AW_2(\operatorname{Law}(LG),\operatorname{Law}(MG)).\]
For arbitrary $L,M\in\bf L$, we again define $d_{\rm ABW}$ using $\AW_2$ but for the processes $X=LG$ and $Y=MG$ both endowed with the Gaussian filtration $\mathcal{G}$.
This requires defining $\AW_2$ for filtered processes, which we opt not to present here.
Instead, one may use the equivalent Procrustes representation
\begin{equation}\label{eq:abw_metric}
 d_{\ABW}(L,M)
 =\min_{O\in\mathbf O}\|L-MO\|_{\rm F},
\end{equation}
where $\|\cdot\|_{\rm F}$ is the Frobenius norm; see \cite{AcciaioBartlGrassHouPammer2026}.

Identifying $L$ with $LO$, $O\in\mathbf O$, gives the quotient space $(\mathbf L/\mathbf O,d_{\ABW})$. 
It turns out that this is an Alexandrov space with nonnegative curvature;
moreover its tangent cones admit explicit descriptions and are Euclidean at invertible factors; see \cite{AcciaioBartlGrassHouPammer2026}.
These geometric facts are central to the proofs below.

\begin{remark}
    We consider here the case that all processes have mean zero for notational simplicity; all results extend to nonzero means as described in Section~\ref{sec:mean}.
Our sensitivity results assume that $L$ is invertible, so the natural filtration of $LG$ is $(\mathcal G_t)$ and the local geometry from \cite{AcciaioBartlGrassHouPammer2026} applies. 
For singular $L$, the usual law of $LG$ need not determine its adapted law under $(\mathcal G_t)$.
Consequently, extending the analysis to singular $L$ would require formulating perturbations at the level of the filtered process $(LG,(\mathcal G_t))$.
\end{remark}

\subsection{Multiperiod sensitivity}

We keep controls as functions of the observed process, as in \eqref{eq:multi_period_opt}.

\begin{assumption}\label{ass:AL}
Each $E_t$ is a nonempty compact convex subset of $\R^d$, and $a\mapsto\ell(x,a)$ is convex on $E$ for every $x\in\R^{dT}$.
\end{assumption}

Next, we require the following growth and regularity assumption on the loss function $\ell$.

\begin{assumption}\label{ass:loss_regular}
The functions $\ell$ and $\nabla_x\ell$ are jointly continuous, and, for some $p>1$ and $C>0$,
\[
 |\nabla_x\ell(x,a)|\le C(1+|x|^{p-1}),
 \qquad (x,a)\in\R^{dT}\times E.
\]
\end{assumption}
Compactness of $E$ also bounds $\ell(0,\cdot)$, so the loss has at most $p$-th-order growth.
Together with Assumption~\ref{ass:AL}, these conditions ensure existence of optimal controls; see Lemma~\ref{lem:predictable_barycenter}.

\begin{example}\label{ex:1}
For $E_t=[-R,R]^d$ with $R>0$, a fixed $x_0\in\R^d$, and functions $h:\R^{dT}\to\R$ and $\tilde\ell:\R\to\R$, consider
\[
 \ell(x,a)=\tilde\ell\!\left(h(x)+
       \sum_{t=1}^T\langle a_t,x_t-x_{t-1}\rangle\right).
\]
Here 
$\langle\cdot,\cdot\rangle$ is the Euclidean inner product.
If, for example, $h$ is continuously differentiable with bounded gradient and $\tilde\ell$ is continuously differentiable with $|\tilde\ell'(z)|\le C(1+|z|^{p-1})$, then Assumption~\ref{ass:loss_regular} holds.
With $a_{T+1}=0$ and $z=h(x)+\sum_t\langle a_t,x_t-x_{t-1}\rangle$,
\[
 \partial_{x_t}\ell(x,a)
 =\tilde\ell'(z)\bigl(\partial_{x_t}h(x)+a_t-a_{t+1}\bigr).
\]
Convexity of $\tilde\ell$ makes this loss convex in $a$.
\end{example}

For every $L\in\mathbf L$, write $v(L):=v(\operatorname{Law}(LG))$ and let
\[\mathcal A^*(L):=\{a\in\mathcal A:\E[\ell(LG,a(LG))]=v(L)\}\]
be the set of optimal controls for $L$.

\begin{theorem}\label{thm:sensitivity_opt_matrix}
Under Assumptions~\ref{ass:AL} and~\ref{ass:loss_regular}, fix an invertible $L\in\mathbf L$ and let
\[
 \Gamma_{\ABW}(L):=\inf_{a\in\mathcal A^*(L)}
 \left(\sum_{t=1}^T\sum_{s=1}^t
 \big\|\E[\partial_{x_t}\ell(LG,a(LG))G_s^\top]\big\|_{\rm F}^2\right)^{1/2}.
\]
Then $\mathcal A^*(L)\neq\emptyset$, the infimum in the definition of $\Gamma_{\ABW}(L)$
is attained, and, as $r\downarrow0$,
\begin{equation*}
 \sup_{ M\in\mathbf L\, : \, d_{\ABW}(L,M)\le r}  v(M)
 =v(L)+r\Gamma_{\ABW}(L)+o(r).
\end{equation*}
\end{theorem}
The proof is postponed to Section~\ref{sec.pr_sens}.

Among the optimal controls in $\mathcal A^*(L)$, the secondary minimization defining $\Gamma_{\ABW}(L)$ selects one with the smallest first-order exposure to Gaussian model perturbations.
The formula applies in every dimension $d$; each expectation inside the sum is a $d\times d$ matrix.

\begin{remark}
It is instructive to compare the sensitivity coefficient $\Gamma_{{\AW_2}}$ in \eqref{eq.sens.aw} for the unrestricted problem with $\Gamma_{\ABW}$ in Theorem~\ref{thm:sensitivity_opt_matrix} for the Gaussian case.
To this end, take $p=2$ in the growth bound of Assumption~\ref{ass:loss_regular}, set $X=LG$ and let $\mathcal F_t=\mathcal G_t$.
We write $\Gamma_{\AW_2}(X)$ for the coefficient at $\operatorname{Law}(X)$.
For each $t$, set
\[
 \mathcal L_t:=\left\{B_1G_1+\cdots+B_tG_t:
                   B_s\in\R^{d\times d},\ s=1,\ldots,t\right\}
 \subseteq L^2(\mathcal F_t;\R^d).
\]
For this comparison, assume that the optimizer $a^*$ is unique and that \eqref{eq.sens.aw} holds.
Repeated applications of Cauchy--Schwarz then give the dual representation
\[
 \Gamma_{\AW_2}(X)
 =\sup_U
       \sum_{t=1}^T\E[\langle\partial_{x_t}\ell(X,a^*(X)),U_t\rangle],
\]
where the supremum is taken over all processes $U$ with $U_t\in L^2(\mathcal F_t;\R^d)$ and $\sum_t\E[|U_t|^2]\le1$.
Similarly,
\[
 \Gamma_{\ABW}(L)
 =\sup_V
       \sum_{t=1}^T\E[\langle\partial_{x_t}\ell(X,a^*(X)),V_t\rangle],
\]
where the supremum is taken over all processes $V$ with $V_t\in\mathcal L_t$ and $\sum_t\E[|V_t|^2]\le1$.
Thus, restricting to Gaussian perturbations  constrains the adapted directions to linear functions of the innovations.
\end{remark}

For the portfolio problem in Example~\ref{ex:1}, under the regularity and convexity conditions stated there, set $X=LG$, $X_0=x_0$, $a_{T+1}=0$, and
\[
 Z_a:=h(X)+\sum_{t=1}^T\langle a_t(X),X_t-X_{t-1}\rangle.
\]
Substituting the spatial derivative from that example into Theorem~\ref{thm:sensitivity_opt_matrix} gives
\[
 \Gamma_{\ABW}(L)
 =\min_{a\in\mathcal A^*(L)}
 \left(\sum_{t=1}^T\sum_{s=1}^t
 \left\|\E\!\left[
 \tilde\ell'(Z_a)
 \bigl(\partial_{x_t}h(X)+a_t(X)-a_{t+1}(X)\bigr)G_s^\top
 \right]\right\|_{\rm F}^2\right)^{1/2}.
\]

Finally, we note that, for
a smooth unique optimizer, Gaussian integration by parts (Stein's identity) gives an explicit formula for the sensitivity coefficient.

\begin{corollary}\label{cor:unique_gamma_explicit}
Under the assumptions of Theorem~\ref{thm:sensitivity_opt_matrix}, suppose the optimal control $a_L^*\in\mathcal A^*(L)$ is unique and continuously differentiable.
Assume $\ell$ has a $C^2$ extension to a neighborhood of $\R^{dT}\times E$ and that $h(g):=\nabla_x\ell(Lg,a_L^*(Lg))$ and $Dh$ have polynomial growth. 
Set
\[
 B:=\E\!\left[(\nabla_x^2\ell)(LG,a_L^*(LG))+
       (\nabla_a\nabla_x\ell)(LG,a_L^*(LG))(Da_L^*)(LG)\right].
\]
Writing $B_{t,s}\in\R^{d\times d}$ for its blocks, the sensitivity coefficient is
\[
 \Gamma_{\ABW}(L)
 =\|\operatorname{Proj}_{\mathbf L}(BL)\|_{\rm F}
 =\left(\sum_{t=1}^T\sum_{s=1}^t
       \left\|\sum_{u=s}^T B_{t,u}L_{u,s}\right\|_{\rm F}^2
       \right)^{1/2},
\]
where $\operatorname{Proj}_{\mathbf L}W$ denotes the orthogonal projection onto $\mathbf L$ for the Frobenius inner product.
\end{corollary}
The proof is postponed to Section~\ref{sec:unique_formulas}.

\subsection{Optimal stopping}
\label{sec:stopping}

Write $\ell_t(x)=\ell(x,t)$ for a stopping loss $\ell:\R^{dT}\times\{1,\ldots,T\}\to\R$, and let $\mathcal T$ be the set of $(\mathcal G_t)$-stopping times with values in $\{1,\ldots,T\}$.
For $L\in \mathbf L $, set
\begin{equation*}
 v^{\rm stop}(L):=\inf_{\tau\in\mathcal T}\E[\ell_\tau(LG)],
\end{equation*}
and let 
\[\mathcal T^*(L):=\{\tau\in\mathcal T:\E[\ell_\tau(LG)]=v^{\rm stop}(L)\}\] 
be the set of optimal stopping times for $L$.

\begin{assumption}\label{ass:stopping_regular}
Each $\ell_t$ depends only on $x_{1:t}$ and is locally Lipschitz on $\R^{dT}$.
We set $\nabla_x\ell_t=0$ wherever the derivative does not exist.
At $L\in\mathbf L$, there is a sufficiently small $r_0>0$ such that
\begin{equation}\label{eq:stopping_integrability}
 \E\!\left[
 \sup_{ M\in\mathbf L \, : \, d_{\ABW}(L,M)\le r_0} 
 \max_{1\le t\le T}
 \left(|\ell_t(MG)|+|\nabla_x\ell_t(MG)|\,|G|\right)
 \right]<\infty.
\end{equation}
\end{assumption}
Note that the finite-horizon Snell recursion guarantees $\mathcal T^*(L)\ne\varnothing$ under this assumption.

\begin{theorem}\label{thm:stop_general}
Under Assumption~\ref{ass:stopping_regular}, fix an invertible $L\in\mathbf L$ and set 
\[
 \Gamma_{\ABW}^{\rm stop}(L):=\inf_{\tau\in\mathcal T^*(L)}
 \left(\sum_{t=1}^T\sum_{s=1}^t
 \big\|\E[\partial_{x_t}\ell_\tau(LG)G_s^\top]\big\|_{\rm F}^2\right)^{1/2}.
\]
Then $\mathcal T^*(L)\neq\emptyset$,
the infimum in the definition of $\Gamma_{\ABW}^{\rm stop}(L)$ is attained, and, as $r\downarrow0$,
\[
 \sup_{ M\in\mathbf L \, : \, d_{\ABW}(L,M)\le r} v^{\rm stop}(M)
 =v^{\rm stop}(L)+r\Gamma_{\rm ABW}^{\rm stop}(L)+o(r).
\]
\end{theorem}
The proof is postponed to Section~\ref{sec:proof_stopping}.

\begin{example}
Let $d=1$, $T=2$, and consider a Gaussian process with initial value $S_0=s_0$:
\[
 S_t=s_0+X_t,\qquad X_1=\sigma_1G_1,\qquad X_2=\sigma_2G_2,
 \qquad L=\operatorname{diag}(\sigma_1,\sigma_2),
\]
where $\sigma_1,\sigma_2>0$.
Stopping at time $t$ gives the payoff $(S_t-s_0)^+=X_t^+$, where $y^+:=\max\{y,0\}$. The corresponding loss $\ell_t(x)=-x_t^+$ is globally Lipschitz, so Theorem~\ref{thm:stop_general} applies.

Write $\varphi(x)=(2\pi)^{-1/2}e^{-x^2/2}$ and $\Phi(x)=\mathbb P(G_1\le x)$ for the standard normal density and distribution function.
The unique optimal rule for $L$ is then $\tau^\ast =1$ if $G_1>k := \frac{\sigma_2\varphi(0)}{\sigma_1}$, and $\tau^\ast=2$ otherwise;
hence $\E[X_{\tau^*}^+]= \sigma_1\varphi(k)+\sigma_2\varphi(0)\Phi(k)$. 
Moreover
\[
\left(\E\left[\partial_{x_t}\ell_{\tau^\ast}(LG)G_s^\top\right]\right)_{t,s=1}^2
=
\begin{pmatrix}
-\varphi(k) & 0\\
\tfrac12\varphi(k) & -\varphi(0)\Phi(k)
\end{pmatrix}
\]
and we conclude that 
\[
 \Gamma_{\ABW}^{\rm stop}(L) =\left(\frac54\varphi(k)^2+\varphi(0)^2\Phi(k)^2\right)^{1/2}.
\]
\end{example}

\section{Proofs}
\label{sec:proofs}
Throughout this section we assume that  $L\in\mathbf L$ is invertible, and write $\gamma:=\operatorname{Law}(G)=\mathcal N(0,I_{dT})$. Unless another law is indicated, expectations and almost-sure statements below are w.r.t.~$\gamma$.
For matrices, we use the Frobenius inner product $\langle A,B\rangle_{\rm F}:=\tr(A^\top B)$.
The norm $\|\cdot\|_{\rm op}$ denotes the operator norm induced by the Euclidean norm.
For a matrix $W$ with $d\times d$ blocks, $\operatorname{Proj}_{\mathbf L}W$ denotes its orthogonal projection onto $\mathbf L$ for the Frobenius inner product.
Its $(t,s)$-block is $W_{t,s}$ when $s\le t$ and zero otherwise.
In particular,
\begin{equation}\label{eq:lower_block_norm_v4}
 \|\operatorname{Proj}_{\mathbf L}W\|_{\rm F}^2
 =\sum_{t=1}^T\sum_{s=1}^t\|W_{t,s}\|_{\rm F}^2.
\end{equation}

\subsection{Geometric reduction}
\label{sec:proof_preliminaries}

To prove our main theorems, we start by recalling some crucial results obtained in our previous work \cite{AcciaioBartlGrassHouPammer2026}. This will lead to a convenient parametrization of adapted Bures-Wasserstein balls,
allowing us to work with  perturbations of the
underlying law along tangent vectors.

As mentioned in the previous section, the quotient space $\mathbf L/\mathbf O$ identifies factors that differ by an orthogonal change of innovations (this follows e.g.\ from \eqref{eq:abw_metric}). 
We denote the equivalence classes by $[M]:=\{MO:O\in\mathbf O\}$.
Equipped with the adapted Bures-Wasserstein distance $d_{\ABW}$,  $\mathbf L/\mathbf O$ is an Alexandrov space with nonnegative curvature; see \cite[Theorem~1.4]{AcciaioBartlGrassHouPammer2026}.
This geometric structure provides a tangent cone at every equivalence class.
Its elements represent initial velocities of geodesics starting at that class, together with limits of such velocities.
For each invertible factor $L$, as considered here, this cone is a Euclidean vector space, which can be identified with the subspace
\[ \mathcal V(L):=\{V\in\mathbf L:(V^\top L)_{t,t}\text{ is symmetric for every }t\};\] 
see \cite[Theorem~1.7]{AcciaioBartlGrassHouPammer2026}.
To understand $\mathcal V(L)$ intuitively, consider a block diagonal skew-symmetric matrix $Q$, that is, $Q_{t,s}=0$ for $t\ne s$ and $Q_{t,t}^\top=-Q_{t,t}$ for every $t$.
The curve $s\mapsto Le^{sQ}$ remains in the same equivalence class of $L$ since $e^{sQ}\in\mathbf O$, yet its matrix velocity at zero is $LQ$.
These velocities along the equivalence class are called vertical directions.
They describe changes of representative and have zero velocity in the quotient.
Each tangent vector at $[L]$ has a unique matrix representative perpendicular to all these directions in the Frobenius inner product.
Such representatives are called horizontal.
Equivalently, for $V\in\mathbf L$, one has $V\in\mathcal V(L)$ if and only if
\begin{equation}\label{eq:horizontal_orthogonality_v4}
 \langle V,LQ\rangle_{\rm F}=0
 \quad\text{for every block diagonal skew-symmetric matrix }Q.
\end{equation}
Indeed, this tests each diagonal block of $V^\top L$ against every skew-symmetric matrix.
We write $\operatorname{Proj}_{\mathcal V(L)}$ for the orthogonal projection onto this space.

The connection between $\mathcal V(L)$ and shortest paths is explicit.
If $d_{\ABW}(L,M)$ is sufficiently small, choose $O\in\mathbf O$ minimizing $\|L-MO\|_{\rm F}$.
Then the unique constant-speed geodesic from $[L]$ to $[M]$ is
\[
 u\mapsto[(1-u)L+uMO],\qquad 0\le u\le1;
\]
see \cite[Theorem~1.9 and Corollary~1.10]{AcciaioBartlGrassHouPammer2026}.
Its initial velocity is represented by the horizontal matrix $MO-L$, whose Frobenius norm is $d_{\ABW}(L,M)$.
Thus, after aligning the endpoint, nearby models have representatives
$L+V$ with $V\in\mathcal V(L)$.
To state that result, set
\[
 \begin{aligned}
 \mathcal V_1(L)&:=\{V\in\mathcal V(L):\|V\|_{\rm F}\le1\}.
 \end{aligned}
\]
For a matrix $M$, let $\sigma_{\min}(M)$ denote its smallest singular value.

\begin{lemma}\label{lem:local_geometry_v4}
For every invertible $L\in\mathbf L$ and $0<r<\sigma_{\min}(L)$,
\begin{equation*}
 \{[M]:d_{\ABW}(L,M)\le r\}
 =\{[L+rV]:V\in\mathcal V_1(L)\}.
\end{equation*}
If $d_{\ABW}(L,M)\le r$, then $M$ is invertible. Moreover, $d_{\ABW}(L,L+V)=\|V\|_{\rm F}$ for every $V\in\mathcal V(L)$ with $\|V\|_{\rm F}\le r$.
\end{lemma}
This local parametrization is a direct consequence of \cite[Theorem~1.9, Corollary~1.10 and Lemma~3.19]{AcciaioBartlGrassHouPammer2026}.

Now note that block diagonal rotations $O\in\mathbf O$ preserve the law and filtration of $G$; i.e.~$OG$ and $G$ have the same law and filtration.
In particular, $MG$ and $MOG$ have the same law,  hence $v(MO)=v(M)$.
Lemma~\ref{lem:local_geometry_v4} therefore yields
\begin{equation}\label{eq:equiv_sens}
 \sup_{M: d_{\ABW}(L,M)\le r}v(M)
 =\sup_{V\in\mathcal V_1(L)}v(L+rV).
\end{equation}
Similarly, composing stopping rules with rotations also gives $v^{\rm stop}(MO)=v^{\rm stop}(M)$, and hence \eqref{eq:equiv_sens} holds with $v^{\rm stop}$ in place of $v$.

The proofs of Theorems~\ref{thm:sensitivity_opt_matrix} (multiperiod optimization) and~\ref{thm:stop_general} (optimal stopping) share the same main ideas, but require different arguments at several points. We therefore present them separately for clarity of exposition.

\subsection{Proof of Theorem~\ref{thm:sensitivity_opt_matrix}}\label{sec.pr_sens}
The proof of Theorem~\ref{thm:sensitivity_opt_matrix} requires several auxiliary lemmas.
Throughout this subsection, Assumptions~\ref{ass:AL} and~\ref{ass:loss_regular} hold and $L\in\mathbf L$ is invertible.
For an ordinary (non-randomized) control $a\in\mathcal A$ and invertible $M\in\mathbf L$, write
\begin{equation*}
W_M(a):=\E[\nabla_x\ell(MG,a(MG))G^\top]
\end{equation*}
and call it sensitivity matrix. The $(t,s)$-block of $W_L(a)$ is $\E[\partial_{x_t}\ell(LG,a(LG))G_s^\top]$.
Thus \eqref{eq:lower_block_norm_v4} rewrites the coefficient defined in Theorem~\ref{thm:sensitivity_opt_matrix} as
\[
 \Gamma_{\ABW}(L)
 =\min_{a\in\mathcal A^*(L)}\|\operatorname{Proj}_{\mathbf L}W_L(a)\|_{\rm F}.
\]

To overcome the uniqueness restriction on optimal actions for $v(L)$ discussed in the introduction, we use a causal enlargement of the admissible class of actions by allowing randomized controls.
Their compact convex class permits an envelope argument that accounts for all optimizers.
Taking conditional means will recover ordinary controls with the same optimal value and sensitivity matrices. Therefore, we introduce randomized controls on the fixed space of innovations.
On $\R^{dT}\times E$, let $G(g,u)=g$ and $A(g,u)=u$ be the coordinate maps.
Define $\mathcal A^{\rm ran}$ to be the following set of probability measures on this space:
\begin{equation}\label{eq:predictable_relaxed_v4}
 \mathcal A^{\rm ran}:=
 \left\{\pi\in\mathcal{P}(\R^{dT}\times E)\ :\,
 \begin{aligned}
 &\operatorname{Law}_{\pi}(G)=\gamma \text{ and, under $\pi$ for every $t$,}\\
 &G_{t:T} \text{ is independent of }(G_{1:t-1},A_{1:t})
 \end{aligned}\right\}.
\end{equation}
Equivalently, for each $\pi \in \mathcal A^{\rm ran}$, there exists a filtration \((\mathcal H_t)\) containing \((\mathcal G_t)\) such that $(G,A) \sim \pi$, \(A\) is \((\mathcal H_t)\)-predictable and each \(G_t\) is independent of \(\mathcal H_{t-1}\).

Equip $\mathcal A^{\rm ran}$ with weak convergence of probability measures on $\R^{dT}\times E$, denoted by $\omega$.
This set is nonempty, since it contains $\gamma\otimes\delta_{u}$ for any $u\in E$.
Moreover, $\mathcal A^{\rm ran}$ is compact, metrizable and convex.
Indeed, its independence conditions are equivalent to
\[
 \E_{\pi}[\varphi(G_{1:t-1},A_{1:t})\psi(G_{t:T})]
 =\E_{\pi}[\varphi(G_{1:t-1},A_{1:t})]\,
   \int\psi(g_{t:T})\,\gamma(dg)
\]
for all bounded continuous functions $\varphi$ and $\psi$.
The Gaussian factor on the right is fixed, so these are weakly closed affine constraints.
The marginal condition is weakly closed as well, and the fixed marginal $\gamma$ and compact action space $E$ give tightness (we refer e.g.\ to \cite{BackhoffBeiglbockLinZalashko2017} for detailed exposition of this by now standard argument).
This proves compactness and convexity.

Note that, for $O\in\mathbf O$, $\operatorname{Law}_{\pi}(OG,A)$ also belongs to $\mathcal A^{\rm ran}$, because rotations preserve the law $\gamma$ and act separately on past and future innovations.

For $\pi\in\mathcal A^{\rm ran}$ and $M\in\mathbf L$, define
\[
 J_M(\pi):=\E_{\pi}[\ell(MG,A)],\qquad
 W_M(\pi):=\E_{\pi}[\nabla_x\ell(MG,A)G^\top].
\]
The class $\mathcal A$ in \eqref{eq:predictable_controls} consists of Borel predictable maps on $\R^{dT}$, so it also parametrizes controls as functions of the innovations.
For $b\in\mathcal A$, let $\pi_b:=\operatorname{Law}_\gamma(G,b(G))$.
This law belongs to $\mathcal A^{\rm ran}$ and is independent of $M$.
For a fixed invertible $M$, an observation-based control $a\in\mathcal A$ corresponds to $b(g)=a(Mg)$ and hence to  $\operatorname{Law}(G,a(MG))=\pi_b$.
Conversely, every $b\in\mathcal A$ corresponds to $a_M(x):=b(M^{-1}x)\in\mathcal A$, because both $M$ and $M^{-1}$ are block lower triangular.
Under this correspondence,
\[
 J_M(\pi_b)=\int\ell(Mg,b(g))\,\gamma(dg),\qquad
 W_M(\pi_b)=W_M(a_M).
\]
Thus, for each fixed $M$, ordinary controls can be regarded as elements of $\mathcal A^{\rm ran}$ through their joint laws with $G$, identifying policies that agree $\operatorname{Law}(MG)$-almost surely.
This identification depends on $M$.

\begin{lemma}\label{lem:uniform_taylor_v3}
The maps $(M,\pi)\mapsto J_M(\pi)$ and $(M,\pi)\mapsto W_M(\pi)$ are jointly continuous on $({\bf L} , \|\cdot\|_{\rm F}) \times (\mathcal A^{\rm ran}, \omega)$. 
Moreover, as $V\in\mathbf L$ tends to zero,
\[
 J_{L+V}(\pi)=J_L(\pi)+\langle W_L(\pi),V\rangle_{\rm F}
                         +o(\|V\|_{\rm F}),
\]
uniformly over $\pi\in\mathcal A^{\rm ran}$.
\end{lemma}

\begin{proof}
We first establish an integrable bound, uniform over $\pi$ and locally uniform in $M$, for the integrands defining $J_M$ and $W_M$.
Compactness of $E$ bounds $\ell(0,\cdot)$, and integrating the gradient growth bound in Assumption~\ref{ass:loss_regular} gives $|\ell(x,u)|\le C'(1+|x|^p)$ for some $C'>0$, uniformly over $u\in E$.
Consequently, for $M$ in a bounded neighborhood of any fixed factor $L$, and for all $u\in E$,
\begin{equation}\label{eq:control_dominating_bound_v4}
 |\ell(Mg,u)|+|\nabla_x\ell(Mg,u)|\,|g|
 \le C'(1+|g|^p).
\end{equation}
Because every $\pi\in\mathcal A^{\rm ran}$ has first marginal $\gamma$, \eqref{eq:control_dominating_bound_v4} gives
\[
 \begin{aligned}
 &\sup_{\pi\in\mathcal A^{\rm ran}}
 \int_{\{|g|>R\}\times E}
 \left(|\ell(Mg,u)|+
       \|\nabla_x\ell(Mg,u)g^\top\|_{\rm F}\right)\,\pi(dg,du)\\
 &\qquad\le C'\int_{\{|g|>R\}}(1+|g|^p)\,\gamma(dg)
 \to0
 \end{aligned}
\]
for $R\to\infty$, uniformly over $M$ in a bounded neighborhood of $L$.
We now prove joint continuity of $J_M(\pi)$ and $W_M(\pi)$ by combining weak convergence on bounded sets with this uniform tail estimate.
For either integrand $F_M(g,u)=\ell(Mg,u)$ or $F_M(g,u)=\nabla_x\ell(Mg,u)g^\top$, choose a continuous cutoff $0\le\chi_R\le1$ equal to one on $\{|g|\le R\}$ and zero on $\{|g|\ge R+1\}$.
If $M_n\to M$ and $\pi_n\to\pi$ weakly, then
\[
 \begin{aligned}
 &\left\|\int\chi_RF_{M_n}\,d\pi_n-\int\chi_RF_M\,d\pi\right\|\\
 &\quad\le\sup_{\substack{|g|\le R+1\\u\in E}}
       \|F_{M_n}(g,u)-F_M(g,u)\|
       +\left\|\int\chi_RF_M\,d\pi_n-\int\chi_RF_M\,d\pi\right\|
       =:{\rm I}_n+{\rm II}_n.
 \end{aligned}
\]
Here $\|\cdot\|=|\cdot|$ when $F_M=\ell$ and $\|\cdot\|=\|\cdot\|_{\rm F}$ when $F_M=\nabla_x\ell\,g^\top$.
By uniform continuity on compact sets we have ${\rm I}_n\to0$, and weak convergence gives ${\rm II}_n\to0$.
The uniform tail bound then gives both joint continuity assertions.

It remains to show that the first-order Taylor remainder is $o(\|V\|_{\rm F})$ uniformly over $\pi\in\mathcal A^{\rm ran}$.
Taylor's formula and the Cauchy--Schwarz inequality (for the Frobenius norm) give, for $V\ne0$,
\[
 \begin{aligned}
 &\sup_{\pi\in\mathcal A^{\rm ran}}
 \frac{|J_{L+V}(\pi)-J_L(\pi)-\langle W_L(\pi),V\rangle_{\rm F}|}
      {\|V\|_{\rm F}}\\
 &\qquad\le\int |g|\sup_{\substack{u\in E\\0\le s\le1}}
 \big|\nabla_x\ell((L+sV)g,u)-\nabla_x\ell(Lg,u)\big|\,\gamma(dg).
 \end{aligned}
\]
For each $g$, the supremum tends to zero by continuity and compactness of $E$.
The integrand is dominated by an integrable multiple of $1+|g|^p$ by \eqref{eq:control_dominating_bound_v4}.
Therefore, dominated convergence proves the uniform remainder.
\end{proof}

For invertible $M\in\mathbf L$, set
\[
 \mathcal A^{\rm ran,*}(M):=\operatorname*{arg\,min}_{\pi\in\mathcal A^{\rm ran}}J_M(\pi).
\]
This set is nonempty and compact by continuity of $J_M$, and convex since $J_M$ is affine in $\pi$.

\begin{lemma}\label{lem:predictable_barycenter}
For every invertible $M\in\mathbf L$,
\begin{equation}\label{eq.eq_values}
 v(M)
 =\min_{a\in\mathcal A}\E[\ell(MG,a(MG))]
 =\min_{\pi\in\mathcal A^{\rm ran}}J_M(\pi).
\end{equation}
Moreover,
\begin{equation}\label{eq.sens_sets}
 \{W_M(a):a\in\mathcal A^*(M)\}
 =\{W_M(\pi):\pi\in\mathcal A^{\rm ran,*}(M)\},
\end{equation}
and this set is compact and convex.
\end{lemma}
\begin{proof}
We first compare the ordinary and randomized optimal values.
Each control $a\in\mathcal A$ induces an admissible law $\pi=\operatorname{Law}(G,a(MG))\in \mathcal A^{\rm ran}$ which satisfies $\E[\ell(MG,a(MG))]=J_M(\pi)$, so
\begin{equation}\label{eq:ordinary_randomized_bound}
 \min_{\pi'\in\mathcal A^{\rm ran}}J_M(\pi')
 \le\inf_{a\in\mathcal A}\E[\ell(MG,a(MG))]=v(M).
\end{equation}
For the reverse inequality, fix any $\pi\in\mathcal A^{\rm ran,*}(M)$, which exists by compactness and continuity.
Disintegrate $\pi(dg,du)=\gamma(dg)\pi_g(du)$ and consider its conditional mean $\bar b(g):=\int_Eu\,\pi_g(du)$.
The independence conditions in \eqref{eq:predictable_relaxed_v4} then give
\[
 \bar b_t(G)=\E_{\pi}[A_t\mid G]
            =\E_{\pi}[A_t\mid G_{1:t-1}]
 \quad\text{almost surely for all $t$}.
\]
Choose Borel versions depending only on the indicated past, with values in $E_t$, modifying them on null sets of past histories if necessary.
This is possible because $E_t$ is closed and convex and hence contains every conditional mean of an $E_t$-valued vector.
Since $M^{-1}$ is block lower triangular, $\bar a_M(x):=\bar b(M^{-1}x)$ belongs to $\mathcal A$.
Jensen's inequality and \eqref{eq:ordinary_randomized_bound} then yield
\begin{equation}\label{eq:control_jensen_equality_v4}
 \begin{aligned}
 v(M)
 &\le\E[\ell(MG,\bar a_M(MG))]
   =\int\ell(Mg,\bar b(g))\,\gamma(dg)\\
 &\le J_M(\pi)
   =\min_{\pi'\in\mathcal A^{\rm ran}}J_M(\pi')
   \le v(M).
 \end{aligned}
\end{equation}
Every inequality is therefore an equality, proving \eqref{eq.eq_values} and optimality of the ordinary control $\bar a_M$.

We next prove that $\bar a_M$ has the same sensitivity matrix as $\pi$, that is, $W_M(\bar a_M)=W_M(\pi)$.
If $\ell(x,\cdot)$ is strictly convex for every $x$, equality in Jensen's inequality in \eqref{eq:control_jensen_equality_v4} implies $\pi_g=\delta_{\bar b(g)}$ for $\gamma$-almost every $g$.
Hence $W_M(\bar a_M)=W_M(\pi)$.
For general convex losses, a further argument is needed:
define
\[
\Delta(g,x):=\int_E\ell(x,u)\,\pi_g(du)-\ell(x,\bar b(g)),
\]
so that $\Delta(g,\cdot)\geq 0$ by convexity of $\ell(x,\cdot)$.
Equation~\eqref{eq:control_jensen_equality_v4} then implies
\[
 \int \Delta(g,Mg)\,\gamma(dg)
 =J_M(\pi)-\E[\ell(MG,\bar a_M(MG))]=0,
\]
and hence $\Delta(g,Mg)=0$ for almost every $g$.
For each such $g$, the point $Mg$ is a minimum of the differentiable function $x\mapsto \Delta(g,x)$.
Here $g$, the conditional distribution $\pi_g$, and its mean $\bar b(g)$, are all held fixed while $x$ varies.
Joint continuity of $(x,u)\mapsto\nabla_x\ell(x,u)$ and compactness of $E$ justify differentiation under the integral, giving
\[
 0=\nabla_x\Delta(g,Mg)
 =\int_E\nabla_x\ell(Mg,u)\,\pi_g(du)
       -\nabla_x\ell(Mg,\bar b(g)).
\]
Multiplication by $g^\top$ and integration give $W_M(\pi)=W_M(\bar a_M)$.
Thus every randomized optimizer has the sensitivity matrix of an ordinary optimizer.
Conversely, every ordinary optimizer induces a randomized optimizer with the same sensitivity matrix, proving the matrix identity in \eqref{eq.sens_sets}.

Finally, the right-hand set in \eqref{eq.sens_sets} is compact and convex because $W_M$ is continuous and affine on the compact convex set $\mathcal A^{\rm ran,*}(M)$.
\end{proof}

\begin{lemma}\label{lem:optimal_horizontality_v4}
For every $\pi\in\mathcal A^{\rm ran,*}(L)$ and every $a\in\mathcal A^*(L)$, we have
\begin{equation}\label{eq.eq_proj}
 \operatorname{Proj}_{\mathcal V(L)}W_L(\pi)
 =\operatorname{Proj}_{\mathbf L}W_L(\pi),
 \qquad
 \operatorname{Proj}_{\mathcal V(L)}W_L(a)
 =\operatorname{Proj}_{\mathbf L}W_L(a).
\end{equation}
\end{lemma}
\begin{proof}
Let $Q$ be block diagonal with skew-symmetric blocks and set
\[\pi_s:=\operatorname{Law}_{\pi}(e^{sQ}G,A)
\] 
for every $s\in\R$.
The law $\pi_s$ belongs to $\mathcal A^{\rm ran}$: its innovation marginal is $\gamma$, and its independence conditions are preserved because $e^{sQ}\in\mathbf O$ rotates past and future innovations separately.
Optimality of $\pi$ therefore implies that
\[
 s\mapsto J_L(\pi_s)=J_{Le^{sQ}}(\pi)
\]
is minimized at $s=0$.
Lemma~\ref{lem:uniform_taylor_v3}, applied to $Le^{sQ}-L=sLQ+o(s)$, gives 
\[\langle W_L(\pi),LQ\rangle_{\rm F}=0.\]
Now let $B:=\operatorname{Proj}_{\mathbf L}W_L(\pi)$.
Since $LQ\in\mathbf L$ and $W_L(\pi)-B$ is orthogonal to $\mathbf L$,
\[
 \langle B,LQ\rangle_{\rm F}
 =\langle W_L(\pi),LQ\rangle_{\rm F}=0.
\]
By \eqref{eq:horizontal_orthogonality_v4}, this means that $B\in\mathcal V(L)$.
The matrix $W_L(\pi)-B$ is orthogonal to $\mathbf L$, and hence to $\mathcal V(L)$, proving the first identity in \eqref{eq.eq_proj}.

For $a\in\mathcal A^*(L)$,  $\operatorname{Law}(G,a(LG))$ belongs to $\mathcal A^{\rm ran,*}(L)$ and has sensitivity matrix $W_L(a)$, which proves the second identity in \eqref{eq.eq_proj}.
\end{proof}

By \eqref{eq:equiv_sens} and Lemma~\ref{lem:predictable_barycenter}, for all sufficiently small $r$, the robust value of the stochastic control problem can be written as
\[
 \sup_{d_{\ABW}(L,M)\le r}v(M)
 =\max_{V\in\mathcal V_1(L)}\min_{\pi\in\mathcal A^{\rm ran}}J_{L+rV}(\pi).
\]
Both optimization sets are compact and convex, and $J_{L+rV}$ is affine in $\pi$ with the uniform first-order expansion established above.
This permits an envelope argument followed by a minimax theorem.
We state the needed result below and give its standard proof in Appendix~\ref{app:compact_envelope}.
In this application, $\mathsf F=\mathbf L$, $\mathsf U=\mathcal V(L)$ and $\mathsf K=\mathcal A^{\rm ran}$.

\begin{lemma}\label{lem:compact_envelope}
Let $\mathsf F$ be a finite-dimensional real Hilbert space, let $\mathsf U\subseteq \mathsf F$ be a linear subspace, and set $\mathsf U_1:=\{v\in \mathsf U:\|v\|\le1\}$.
Denote the orthogonal projection on $\mathsf U$ by $\operatorname{Proj}_{\mathsf U}$.
Let $\mathsf K$ be a nonempty compact metrizable convex set in a locally convex vector space.
Let $\mathcal N$ be an open neighborhood of $0$ in $\mathsf F$, and suppose $\Psi\colon\mathcal N\times\mathsf K\to\R$ is jointly continuous and affine in its second argument.
Assume that, as $h\to0$,
\begin{equation*}
 \Psi(h,k)=\Psi(0,k)+\langle w(k),h\rangle+o(\|h\|)
\end{equation*}
uniformly over $k\in \mathsf K$, where $w:\mathsf K\to \mathsf F$ is continuous and affine.
Finally, let $\mathsf K^*:=\operatorname*{arg\,min}_{k\in \mathsf K}\Psi(0,k)$.

Then $\mathsf K^*$ is nonempty, compact and convex, and, as $r\downarrow0$, 
\[
 \max_{v\in \mathsf U_1}\min_{k\in\mathsf K}\Psi(rv,k)=\min_{k\in\mathsf K}\Psi(0,k)+r\Gamma+o(r),
\]
where
\[ \Gamma
 =\max_{v\in \mathsf U_1}\min_{k\in \mathsf K^*}\langle w(k),v\rangle
 =\min_{k\in \mathsf K^*}\|\operatorname{Proj}_{\mathsf U}w(k)\|.
\]
All extrema in these formulas are attained.
\end{lemma}
We can now prove our first main theorem.
\begin{proof}[Proof of Theorem~\ref{thm:sensitivity_opt_matrix}]
Recall that, by \eqref{eq:equiv_sens} and Lemma~\ref{lem:predictable_barycenter}, for all sufficiently small $r>0$ we have
\begin{equation}\label{eq:control_robust_reduction_v4}
 \begin{aligned}
 \sup_{d_{\ABW}(L,M)\le r}v(M)
 =\sup_{V\in\mathcal V_1(L)}v(L+rV)=\sup_{V\in\mathcal V_1(L)}
       \min_{\pi\in\mathcal A^{\rm ran}}J_{L+rV}(\pi),
 \end{aligned}
\end{equation}
where, as above, $J_M(\pi)=\E_\pi[\ell(MG,A)]$.
Now, define
\[
 \Psi(V,\pi):=J_{L+V}(\pi),\qquad
 w(\pi):=\operatorname{Proj}_{\mathbf L}W_L(\pi)
\]
for $V\in\mathbf L$ and $\pi\in\mathcal A^{\rm ran}$.
We apply Lemma~\ref{lem:compact_envelope} with $\mathsf F=\mathbf L$, $\mathsf U=\mathcal V(L)$ and $\mathsf K=\mathcal A^{\rm ran}$.
The set $\mathsf K$ is compact, metrizable and convex; $\Psi(V,\cdot)$ is affine for every $V$, and $w$ is affine.
Lemma~\ref{lem:uniform_taylor_v3} gives joint continuity and the uniform expansion, since, for every $V\in\mathbf L$,
\[
 \langle W_L(\pi),V\rangle_{\rm F}
 =\langle\operatorname{Proj}_{\mathbf L}W_L(\pi),V\rangle_{\rm F}
 =\langle w(\pi),V\rangle_{\rm F}.
\]
By Lemma~\ref{lem:predictable_barycenter}, $\min_{\pi\in\mathsf K}\Psi(0,\pi)=v(L)$ and $\mathsf K^*=\mathcal A^{\rm ran,*}(L)$.
Thus, by \eqref{eq:control_robust_reduction_v4}, 
\[
 \sup_{V\in\mathcal V_1(L)}\min_{\pi\in\mathsf K}\Psi(rV,\pi)
 =\sup_{d_{\ABW}(L,M)\le r}v(M).
\]
Since $\mathcal V(L)\subseteq\mathbf L$, orthogonal projection first onto $\mathbf L$ and then onto $\mathcal V(L)$ is the same as projection directly onto $\mathcal V(L)$; hence
\[
 \operatorname{Proj}_{\mathcal V(L)}w(\pi)
 =\operatorname{Proj}_{\mathcal V(L)}W_L(\pi).
\]
Therefore, by Lemma \ref{lem:compact_envelope} and \eqref{eq:control_robust_reduction_v4}, 
\[
 \sup_{d_{\ABW}(L,M)\le r}v(M)
 =v(L)+r\min_{\pi\in\mathcal A^{\rm ran,*}(L)}
       \|\operatorname{Proj}_{\mathcal V(L)}W_L(\pi)\|_{\rm F}+o(r).
\]

It remains to show that
\[
 \min_{\pi\in\mathcal A^{\rm ran,*}(L)}
       \|\operatorname{Proj}_{\mathcal V(L)}W_L(\pi)\|_{\rm F}
       =\Gamma_{\ABW}(L).
\]
By Lemma~\ref{lem:predictable_barycenter}, for every $\pi\in\mathcal A^{\rm ran,*}(L)$ there is $a\in\mathcal A^*(L)$ with $W_L(\pi)=W_L(a)$.
Lemma~\ref{lem:optimal_horizontality_v4}  then gives
\[
 \begin{aligned}
 \|\operatorname{Proj}_{\mathcal V(L)}W_L(\pi)\|_{\rm F}
 &=\|\operatorname{Proj}_{\mathbf L}W_L(\pi)\|_{\rm F}=\|\operatorname{Proj}_{\mathbf L}W_L(a)\|_{\rm F}\\
 &=\left(\sum_{t=1}^T\sum_{s=1}^t
       \big\|\E[\partial_{x_t}\ell(LG,a(LG))G_s^\top]\big\|_{\rm F}^2
       \right)^{1/2}.
 \end{aligned}
\]
Conversely, every control $a\in\mathcal A^*(L)$ induces an optimal randomized law with the same sensitivity matrix.
The statement then follows by taking minima.

Finally, attainment of a minimizer in $\Gamma_{\rm ABW}(L)$ follows from compactness.
\end{proof}

\begin{remark}
When $\ell(x,\cdot)$ is not necessarily convex, Theorem~\ref{thm:sensitivity_opt_matrix} remains valid for the randomized control problem, with $v(M)$ replaced by $\inf_{\pi\in\mathcal A^{\rm ran}}J_M(\pi)$ and the minimum defining $\Gamma_{\ABW}$ taken over optimal randomized controls.
\end{remark}

\subsection{Formulas for a unique optimal control}
\label{sec:unique_formulas}

\begin{proof}[Proof of Corollary~\ref{cor:unique_gamma_explicit}]
Set
\[
 W:=W_L(a_L^*)=\E[\nabla_x\ell(LG,a_L^*(LG))G^\top].
\]
Since the optimal control is unique, Theorem~\ref{thm:sensitivity_opt_matrix} gives
\[
 \Gamma_{\ABW}(L)=\|\operatorname{Proj}_{\mathbf L}W\|_{\rm F}.
\]
We compute $W$ by Gaussian integration by parts.
Define 
\[h(g):=\nabla_x\ell(Lg,a_L^*(Lg)),\] 
so that $W=\E[h(G)G^\top]$.
First, Gaussian integration by parts turns this expectation into the expected Jacobian of $h$.
Indeed, the polynomial growth assumptions make $h_i(G)G_j$ and $\partial_{g_j}h_i(G)$ integrable, and Stein's identity gives
\[
 W_{ij}=\E[h_i(G)G_j]
       =\E[\partial_{g_j}h_i(G)],
 \qquad i,j=1,\ldots,dT.
\]
In matrix form, $W=\E[Dh(G)]$.

To compute this Jacobian, recall that $\nabla_x\ell(x,a)$ differentiates the loss with the action $a$ held fixed.
After substituting $a=a_L^*(x)$, by the chain rule, 
\[
 \begin{aligned}
 D_x[\nabla_x\ell(x,a_L^*(x))]
 &=\nabla_x^2\ell(x,a_L^*(x))+(\nabla_a\nabla_x\ell)(x,a_L^*(x))Da_L^*(x).
 \end{aligned}
\]
Here $Da_L^*$ has control components as rows and state coordinates as columns; correspondingly, the $(i,j)$-entry of $\nabla_a\nabla_x\ell$ is $\partial_{a_j}\partial_{x_i}\ell$.
Finally, the chain rule for $x=Lg$ gives
\[
 Dh(g)=\left.D_x[\nabla_x\ell(x,a_L^*(x))]\right|_{x=Lg}L.
\]
Combining this with Stein's identity yields
\[
 W=\E[Dh(G)]
  =\E\!\left[(\nabla_x^2\ell)(LG,a_L^*(LG))+
       (\nabla_a\nabla_x\ell)(LG,a_L^*(LG))(Da_L^*)(LG)\right]L=BL.
\]
Finally, block lower triangularity of $L$ gives $(BL)_{t,s}=\sum_{u=s}^T B_{t,u}L_{u,s}$.
Substituting $W=BL$ into the expression for $\Gamma_{\ABW}(L)$ and using \eqref{eq:lower_block_norm_v4} proves both asserted formulas.
\end{proof}

\subsection{Proof of Theorem~\ref{thm:stop_general}}
\label{sec:proof_stopping}

Throughout this subsection we work under Assumption~\ref{ass:stopping_regular} and fix the invertible matrix $L$ of Theorem~\ref{thm:stop_general}.
Fix $r_0$ from Assumption~\ref{ass:stopping_regular} so that $r_0<\min\{1,\sigma_{\min}(L)\}$. By Lemma~\ref{lem:local_geometry_v4}, every $M\in\mathbf L$ with $\|M-L\|_{\rm F}\le r_0$ is invertible.
A randomized stopping time is a probability measure $\xi$ on $\R^{dT}\times\{1,\ldots,T\}$ with first marginal $\gamma$ such that
\[
 \xi(dg,\{t\})=\gamma(dg)q_t(g),\qquad t=1,\ldots,T,
\]
where each $q_t$ is $\mathcal G_t$-measurable. An ordinary stopping time $\tau$ corresponds to $\xi(dg,dt)=\gamma(dg)\delta_{\tau(g)}(dt)$.
As for randomized controls, the adaptedness constraints are weakly closed and affine. The fixed marginal and finitely many $t$'s give tightness, so the set $\mathcal T^{\rm ran}$ of randomized stopping times is convex and weakly compact by Prokhorov's theorem.

For $\xi\in\mathcal T^{\rm ran}$ and $M\in\mathbf L$ with $\|M-L\|_{\rm F}<r_0$, define
\[
 I_M(\xi):=\int\ell_t(Mg)\,\xi(dg,dt),\qquad
 U_M(\xi):=\int\nabla_x\ell_t(Mg)g^\top\,\xi(dg,dt).
\]
Both maps are affine in $\xi$.
With minor abuse of notation, we use the same notation for an ordinary stopping time $\tau$, and write 
\[
 I_M(\tau):=\E[\ell_\tau(MG)],\qquad
 U_M(\tau):=\E[\nabla_x\ell_\tau(MG)G^\top].
\]

We start with the analogue of Lemma~\ref{lem:uniform_taylor_v3}.
\begin{lemma}\label{lem:stop_relaxation_v4}
The maps $(M,\xi)\mapsto I_M(\xi)$ and $(M,\xi)\mapsto U_M(\xi)$ are jointly continuous for $\|M-L\|_{\rm F}<r_0$ and $\xi\in\mathcal T^{\rm ran}$, with Frobenius norm on $\R^{dT\times dT}$ and weak convergence on $\mathcal T^{\rm ran}$.
Moreover, as $V\in\mathbf L$ tends to zero,
\[
 I_{L+V}(\xi)
 =I_L(\xi)+\langle U_L(\xi),V\rangle_{\rm F}
          +o(\|V\|_{\rm F}),
\]
uniformly over $\xi\in\mathcal T^{\rm ran}$.
\end{lemma}

\begin{proof}
We first prove joint continuity. For $g\in\R^{dT}$, set
\[
K_L(g):=\sup_{\substack{M\in\mathbf L\\ \|M-L\|_{\rm F}\le r_0}}
 \max_{1\le t\le T}\bigl(|\ell_t(Mg)|+|\nabla_x\ell_t(Mg)|\,|g|\bigr).
\]
Then $K_L\in L^1(\gamma)$ by \eqref{eq:stopping_integrability}, since
$d_{\ABW}(L,M)\le\|M-L\|_{\rm F}$.

Let $M_n\to M$ in the Frobenius norm, with $\|M-L\|_{\rm F}<r_0$, and let $\xi^n\to\xi$ weakly.

Since all stopping laws have first marginal $\gamma$, inserting a continuous cutoff $0\le\chi_R\le1$, equal to one on $|g|\le R$ and zero on $|g|\ge R+1$, changes either integral by at most $\int_{|g|>R}K_L\,d\gamma$.
For fixed $R$, $\ell_t(M_n g)\to\ell_t(Mg)$ uniformly on the support of $\chi_R$.
Weak convergence followed by $R\to\infty$ gives $I_{M_n}(\xi^n)\to I_M(\xi)$.

For $U_M$, fix $t,i$ and set $D_h(x):=(\ell_t(x+he_i)-\ell_t(x))/h$.
For fixed $h\ne0$ the same argument on the cutoff support applies to the continuous function $D_h$.
Since $\xi(dg,\{t\})\le\gamma(dg)$, the error from replacing $\partial_i\ell_t$ by $D_h$ satisfies
\[
 \begin{aligned}
 &\left\|\int\chi_R(g)(D_h-\partial_i\ell_t)(Mg)\,g^\top\,\xi(dg,\{t\})\right\|\\
 &\qquad\le (R+1)\int_{|g|\le R+1}|D_h-\partial_i\ell_t|(Mg)\,\gamma(dg)
 \le (R+1)C\int_B |D_h-\partial_i\ell_t|(x)\,dx \longrightarrow 0.
 \end{aligned}
\]
Here $B:=\{x\in\R^{dT}:|x|\le (R+1)(\|L\|_{\rm F}+1)\}$ and $C$ is a common bound on the densities of $MG$ for $\|M-L\|_{\rm F}\le r_0$.
By Rademacher's theorem, $D_h-\partial_i\ell_t\to0$ Lebesgue-almost everywhere.
The local Lipschitz bound on a neighborhood of $B$ gives the limit by dominated convergence, uniformly in $M$ and $\xi$.
Thus $U_{M_n}(\xi^n)\to U_M(\xi)$.

We proceed to prove the expansion formula.  For $t\in\{1,\ldots,T\}, V\in\mathbf L$ and $g\in\R^{dT}$, set
\[
 R_{t,V}(g):=\ell_t((L+V)g)-\ell_t(Lg)-\nabla_x\ell_t(Lg)\cdot Vg .
\]
Since $\sum_{t=1}^Tq_t=1$, for $V\ne0$ we have
\[
 \sup_{\xi\in\mathcal T^{\rm ran}}
 \frac{|I_{L+V}(\xi)-I_L(\xi)-\langle U_L(\xi),V\rangle_{\rm F}|}{\|V\|_{\rm F}}
 \le \int\max_{1\le t\le T}\frac{|R_{t,V}(g)|}{\|V\|_{\rm F}}\,\gamma(dg).
\]
Rademacher's theorem gives differentiability of every $\ell_t$ at $LG$ almost surely, so the integrand tends to zero.
For each small $V$, the path $s\mapsto\ell_t((L+sV)g)$ is absolutely continuous. Since each $(L+sV)G$ has a density, Fubini gives its derivative $\nabla_x\ell_t((L+sV)g)\cdot Vg$ for almost every $s$, for $\gamma$-almost every $g$. Integrating in $s$ bounds the displayed integrand by $2K_L(g)$.
Dominated convergence proves the claimed expansion formula.
\end{proof}

The next lemma uses the fact that $\mathcal G_t$ is atomless to replace a randomized stopping time by an ordinary one with the same expected payoff.

\begin{lemma}\label{lem:stop_vector_purification_v4}
Let $Z_1,\ldots,Z_T$ be integrable $\R^m$-valued random vectors, not necessarily adapted.
For every randomized stopping time $\xi\in\mathcal T^{\rm ran}$, there is an ordinary stopping time $\tau\in\mathcal T$ such that
\[
 \int Z_t(g)\,\xi(dg,dt)=\E[Z_\tau].
\]
\end{lemma}

\begin{proof}
We prove the assertion for randomized stopping times supported on $\{t_0,\ldots,T\}$ by backward induction on $t_0$.
The case $t_0=T$ is trivial, since the only randomized stopping time is deterministic, corresponding to $\tau=T$.

Now suppose the assertion holds for $\{t_0+1,\ldots,T\}$ and let $(q_t)_{t=t_0}^T$ be the densities of a randomized stopping time supported on $\{t_0,\ldots,T\}$.
Set $p:=1-q_{t_0}$ and, for $t>t_0$, set
\[
 \widehat q_t:=
 \begin{cases}
 q_t/p,&p>0,\\
 \mathbf1_{\{t=T\}},&p=0.
 \end{cases}
\]
Then $(\widehat q_t)_{t=t_0+1}^T$ is an admissible density since $p$ is $\mathcal G_{t_0}$-measurable.
Applying the induction hypothesis to this density and the integrable vectors $(pZ_t)_{t=t_0+1}^T$ gives an ordinary stopping time $\sigma\in\{t_0+1,\ldots,T\}$ with
\[
 \E[pZ_\sigma]
 =\sum_{t=t_0+1}^T\E[\widehat q_t\,pZ_t]
 =\sum_{t=t_0+1}^T\E[q_tZ_t].
\]

We want to construct an event $A\in\mathcal G_{t_0}$ such that
\[
 \gamma(A)=\E[q_{t_0}],\qquad
 \E[\mathbf1_A Z_{t_0}]=\E[q_{t_0}Z_{t_0}],\qquad
 \E[\mathbf1_A Z_\sigma]=\E[q_{t_0}Z_\sigma].
\]
Then $\tau:=t_0\mathbf1_A+\sigma\mathbf1_{A^c}$ is a stopping time and, since $p=1-q_{t_0}$, the induction identity gives
\[
 \E[Z_\tau]
 =\E[\mathbf1_A Z_{t_0}+\mathbf1_{A^c}Z_\sigma]=\E[q_{t_0}Z_{t_0}+pZ_\sigma]
 =\sum_{t=t_0}^T\E[q_tZ_t].
\]

To construct $A$, consider the vector measure
\[
 \mu(B):=\E[\mathbf1_B(1,Z_{t_0},Z_\sigma)]\in\R^{1+2m},
 \qquad B\in\mathcal G_{t_0}.
\]
Its coordinates are absolutely continuous with respect to the atomless measure $\gamma$ on $\mathcal G_{t_0}$.
By Lyapunov's convexity theorem \cite[Theorem~13.33]{AliprantisBorder2006}, its range
\[
 \mathcal C:=\{\mu(B):B\in\mathcal G_{t_0}\}
\]
is compact and convex. Since $q_{t_0}=\int_0^1\mathbf1_{\{q_{t_0}>u\}}\,du$, Fubini's theorem gives
\[
 \E[q_{t_0}(1,Z_{t_0},Z_\sigma)]
 =\int_0^1\mu(\{q_{t_0}>u\})\,du.
\]
The right-hand side is an average of points in $\mathcal C$, so it belongs to $\mathcal C$.
Thus it equals $\mu(A)$ for some $A\in\mathcal G_{t_0}$, which gives the three required equalities and completes the induction.
\end{proof}

For $M\in\mathbf L$ with $\|M-L\|_{\rm F}<r_0$, set
\[
 \mathcal T^{\rm ran,*}(M):=\operatorname*{arg\,min}_{\xi\in\mathcal T^{\rm ran}}I_M(\xi).
\]
This set is nonempty, compact and convex by Lemma~\ref{lem:stop_relaxation_v4} and the affinity of $I_M$.

\begin{lemma}\label{lem:stop_gradient_images_v4}
For every $M\in\mathbf L$ with $\|M-L\|_{\rm F}<r_0$,
\[
 v^{\rm stop}(M)
 =\min_{\tau\in\mathcal T} I_M(\tau)
 =\min_{\xi\in\mathcal T^{\rm ran}}I_M(\xi).
\]
Moreover,
\begin{equation}\label{eq.UM}
 \{U_M(\tau):\tau\in\mathcal T^*(M)\}
 =\{U_M(\xi):\xi\in\mathcal T^{\rm ran,*}(M)\}.
\end{equation}
In particular, this set of matrices is compact and convex.
\end{lemma}

\begin{proof}
Every ordinary stopping time $\tau$ induces a randomized stopping time $\xi$ with $I_M(\xi)=I_M(\tau)$, so
\[
 \min_{\xi\in\mathcal T^{\rm ran}}I_M(\xi)\le v^{\rm stop}(M).
\]
The minimum over $\mathcal T^{\rm ran}$ exists by continuity and compactness.
Conversely, let $\xi\in\mathcal T^{\rm ran}$ and apply Lemma~\ref{lem:stop_vector_purification_v4} with $Z_t=\ell_t(MG)$.
This gives an ordinary stopping time $\tau$ with $I_M(\tau)=I_M(\xi)$, proving the reverse inequality and attainment by an ordinary stopping time.

To prove \eqref{eq.UM}, note that clearly
\[
 \{U_M(\tau):\tau\in\mathcal T^*(M)\}
 \subseteq \{U_M(\xi):\xi\in\mathcal T^{\rm ran,*}(M)\}.
\]
For the reverse inclusion, let $\xi\in\mathcal T^{\rm ran,*}(M)$ and apply Lemma~\ref{lem:stop_vector_purification_v4} once again, 
this time with $Z_t=( \ell_t(MG),\nabla_x\ell_t(MG)G^\top)$.
By \eqref{eq:stopping_integrability}, $Z_t\in L^1(\gamma)$.
(Note that $Z_t$ need not be $\mathcal G_t$-measurable, which Lemma~\ref{lem:stop_vector_purification_v4} permits.)
Thus there is $\tau\in\mathcal T$ such that
\[
 I_M(\tau)=I_M(\xi)=v^{\rm stop}(M),\qquad
 U_M(\tau)=U_M(\xi).
\]
Hence $\tau\in\mathcal T^*(M)$, proving the reverse inclusion.

Finally, $\mathcal T^{\rm ran,*}(M)$ is nonempty, compact and convex because $I_M$ is continuous and affine.
Its image under the continuous affine map $U_M$ is therefore compact and convex.
\end{proof}

\begin{lemma}\label{lem:stop_horizontality_v4}
For every $\xi\in\mathcal T^{\rm ran,*}(L)$,
\[
 \operatorname{Proj}_{\mathcal V(L)}U_L(\xi)
 =\operatorname{Proj}_{\mathbf L}U_L(\xi).
\]
\end{lemma}
The proof  follows essentially from the same arguments as those in the proof of 
Lemma~\ref{lem:optimal_horizontality_v4}; we give it for completeness.

\begin{proof}
Let $Q$ be block diagonal with skew-symmetric blocks and set
$
 \xi_s:=\operatorname{Law}_\xi(e^{sQ}G,t)$ 
 for $s\in\R$.
Then $\xi_s\in \mathcal T^{\rm ran}$ and 
$
 s\mapsto  I_L(\xi_s)=I_{Le^{sQ}}(\xi)
$
has a minimum at zero by optimality of $\xi$.
Lemma~\ref{lem:stop_relaxation_v4}, applied to $Le^{sQ}-L=sLQ+o(s)$, gives
\[
 \langle U_L(\xi),LQ\rangle_{\rm F}=0.
\]
Set $B:=\operatorname{Proj}_{\mathbf L}U_L(\xi)$.
Since $LQ\in\mathbf L$, we have $\langle B,LQ\rangle_{\rm F}=0$ for every such $Q$, so $B\in\mathcal V(L)$ by \eqref{eq:horizontal_orthogonality_v4}.
The matrix $U_L(\xi)-B$ is orthogonal to $\mathbf L$ and hence to $\mathcal V(L)$, proving the assertion.
\end{proof}

With the preparatory lemmas in place, Theorem~\ref{thm:stop_general} follows from Lemma~\ref{lem:compact_envelope} as in the proof of Theorem~\ref{thm:sensitivity_opt_matrix}; we include the argument for completeness.

\begin{proof}[Proof of Theorem~\ref{thm:stop_general}]
By Lemma~\ref{lem:local_geometry_v4}, rotation invariance of $v^{\rm stop}$ and Lemma~\ref{lem:stop_gradient_images_v4}, for all sufficiently small $r>0$,
\[
 \begin{aligned}
 \sup_{d_{\ABW}(L,M)\le r}v^{\rm stop}(M)
 &=\sup_{V\in\mathcal V_1(L)}v^{\rm stop}(L+rV)\\
 &=\sup_{V\in\mathcal V_1(L)}
      \min_{\xi\in\mathcal T^{\rm ran}}I_{L+rV}(\xi).
 \end{aligned}
\]
Apply Lemma~\ref{lem:compact_envelope} with $\mathsf F=\mathbf L$, $\mathsf U=\mathcal V(L)$, $\mathsf K=\mathcal T^{\rm ran}$,
$\Psi(V,\xi):=I_{L+V}(\xi)$ and $w(\xi):=\operatorname{Proj}_{\mathbf L}U_L(\xi)$.
Lemma~\ref{lem:stop_relaxation_v4} supplies continuity and the uniform expansion, so
\[
 \sup_{d_{\ABW}(L,M)\le r}v^{\rm stop}(M)
 =v^{\rm stop}(L)+r\min_{\xi\in\mathcal T^{\rm ran,*}(L)}
 \big\|\operatorname{Proj}_{\mathcal V(L)}U_L(\xi)\big\|_{\rm F}+o(r).
\]
Finally, Lemmas~\ref{lem:stop_horizontality_v4} and~\ref{lem:stop_gradient_images_v4}, together with \eqref{eq:lower_block_norm_v4}, give
\[
 \begin{aligned}
\min_{\xi\in\mathcal T^{\rm ran,*}(L)}
 \big\|\operatorname{Proj}_{\mathcal V(L)}U_L(\xi)\big\|_{\rm F}
 &=\min_{\tau\in\mathcal T^*(L)}
 \big\|\operatorname{Proj}_{\mathbf L}U_L(\tau)\big\|_{\rm F}
 =\Gamma_{\ABW}^{\rm stop}(L).
 \end{aligned}
\]
The minimum is attained by compactness of the matrix set in Lemma~\ref{lem:stop_gradient_images_v4}.
\end{proof}

\section{Concluding comments}
\subsection{Gaussian processes with non-zero mean}
\label{sec:mean}
In the preceding sections we considered mean-zero Gaussian processes to focus on the geometry of their covariances. When the means vary, they simply contribute their squared Euclidean distance. For $l,m\in\R^{dT}$ and $L,M\in\mathbf L$, define
\[
 d_{\ABW}^2\bigl((l,L),(m,M)\bigr)
 :=|l-m|^2+d_{\ABW}^2(L,M).
\]
For invertible $L,M$, this equals
$\AW_2^2(\mu,\nu)$, where $\mu=\Law(l+LG)$ and $\nu=\Law(m+MG)$; see
\cite{AcciaioBartlGrassHouPammer2026}.
Focusing on the analogue of the control problem \eqref{eq:multi_period_opt} in this setting, write
\[
 v(l,L):=\inf_{a\in\mathcal A}\E[\ell(l+LG,a(l+LG))]
\]
and denote its set of optimal controls by $\mathcal A^*(l,L)$.

\begin{corollary}\label{cor:nonzero_mean}
Suppose that Assumptions~\ref{ass:AL} and~\ref{ass:loss_regular} are satisfied. Fix
$l\in\R^{dT}$ and an invertible $L\in\mathbf L$, and set $X=l+LG$.
Define
\[
 \Gamma_{\ABW}(l,L):=\min_{a\in\mathcal A^*(l,L)}
 \left(
   \big|\E[\nabla_x\ell(X,a(X))]\big|^2
   +\sum_{t=1}^T\sum_{s=1}^t
    \big\|\E[\partial_{x_t}\ell(X,a(X))G_s^\top]\big\|_{\rm F}^2
 \right)^{1/2}.
\]
The minimum in the definition of $\Gamma_{\ABW}(l,L)$ is attained and, as $r\downarrow0$,
\begin{align*}
 \sup_{m,M \, : \, d_{\ABW}((l,L),(m,M))\le r}v(m,M)
 =v(l,L)+r\Gamma_{\ABW}(l,L)+o(r).
\end{align*}
\end{corollary}

\begin{proof}
Write $X=l+LG$ for the reference process. By \eqref{eq:abw_metric}, the Gaussian processes in a sufficiently small ball of radius $r$ are represented by $(l+h,L+V)$ with $V\in\mathbf L$ and $|h|^2+\|V\|_{\rm F}^2\le r^2$. Under the same innovations $G$, the perturbed process is $(l+h)+(L+V)G=X+h+VG$.

By Assumption~\ref{ass:loss_regular}, $\ell(\cdot,a)$ is continuously differentiable for each $a\in E$. For a fixed randomized control $\pi$, expanding in $X$ with $A$ held fixed gives
\[
 \begin{aligned}
 &\E_\pi[\ell(X+h+VG,A)]-\E_\pi[\ell(X,A)]\\
 &\quad=\E_\pi[\nabla_x\ell(X,A)]\cdot h
 +\langle\E_\pi[\nabla_x\ell(X,A)G^\top],V\rangle_{\rm F}+o(r).
 \end{aligned}
\]
Indeed, $|h+VG|\le r(1+|G|)$. By the mean value theorem, the absolute error in this expansion is at most
\[
 r\,\E\!\left[(1+|G|)\!
 \sup_{a\in E,\,|z|\le r(1+|G|)}
 |\nabla_x\ell(X+z,a)-\nabla_x\ell(X,a)|\right].
\]
For each fixed $G$, the supremum tends to zero by continuity of $\nabla_x\ell$ and compactness of $E$. For $r\le1$, Assumption~\ref{ass:loss_regular} bounds the integrand by $C'(1+|G|^p)$. Dominated convergence therefore gives $o(r)$, uniformly in $\pi$ since $G$ has law $\gamma$ under every randomized control $\pi$.

Minimizing the expected loss over $\pi\in \mathcal A^{\rm ran}$ gives the optimal value at each model by Lemma~\ref{lem:predictable_barycenter}, applied to the translated loss. 
Lemma~\ref{lem:compact_envelope}, applied on $\R^{dT}\times\mathbf L$, gives the first-order coefficient $\Gamma_{\mathrm{ABW}}(l,L)$ as the minimum, over $\pi$ optimal for $(l,L)$, of
\[
 \left(|\E_\pi[\nabla_x\ell(X,A)]|^2+
 \|\operatorname{Proj}_{\mathbf L}\E_\pi[\nabla_x\ell(X,A)G^\top]\|_{\rm F}^2\right)^{1/2}.
\]
The optimal randomized controls form a nonempty compact set: they minimize a continuous loss on the compact set $\mathcal A^{\rm ran}$. The displayed norm is continuous in $\pi$ by the same truncation argument as in Lemma~\ref{lem:uniform_taylor_v3}, so it attains its minimum there. For a minimizing $\pi$, Lemma~\ref{lem:predictable_barycenter} gives an ordinary optimal control $a$ with $\nabla_x\ell(X,a(X))=\E_\pi[\nabla_x\ell(X,A)\mid G]$. Taking expectations, also after multiplication by $G^\top$, gives
\[
 \begin{aligned}
 \E[\nabla_x\ell(X,a(X))]&=\E_\pi[\nabla_x\ell(X,A)],\\
 \E[\nabla_x\ell(X,a(X))G^\top]&=\E_\pi[\nabla_x\ell(X,A)G^\top].
 \end{aligned}
\]
By \eqref{eq:lower_block_norm_v4}, $a$ therefore attains the minimum defining $\Gamma_{\ABW}(l,L)$.
\end{proof}

Finally, we note that the extension to general means also applies to the optimal stopping setting. Specifically, if the bound \eqref{eq:stopping_integrability} holds locally in $(l,L)$ with $1+|G|$ replacing $|G|$ in the gradient term, then the analogue of Corollary~\ref{cor:nonzero_mean} holds for optimal stopping.

\subsection{Technical differences to related works}
The proofs presented in this article differ from those in \cite{BartlWiesel2023}, and it is natural to ask why.
First, under the assumptions of \cite{BartlWiesel2023}, which require uniqueness of the optimizer and include strong convexity for the control problem, one can adapt their arguments to show that optimizers of the robust problem ($r>0$) converge to the unique optimizer for the reference model as $r\downarrow0$, without using Lemma~\ref{lem:compact_envelope} or randomized stopping times.
At the same time, even in this more restrictive framework, identifying the Gaussian sensitivity still requires a separate geometric analysis (Lemma~\ref{lem:local_geometry_v4}).
More generally, without uniqueness of optimal controls, the arguments of \cite{BartlWiesel2023} do not apply, and the possible lack of suitable compactness for $\mathcal A^*(L)$ (or for families of robust optimizers as $r\downarrow0$) poses a major technical challenge; see also the discussion in \cite{JiangObloj2024}.
Thus, new arguments are needed in either case.

Related works also allow non-uniqueness, but with different structural assumptions.
In the hedging problems of \cite{SaulduboisTouzi2024,Sauldubois2026StaticHedging},
all admissible zero-cost hedges are optimal under the reference
law, and the first-order problem selects among them by minimizing
a derivative norm. These arguments exploit the linear hedging structure and
assume differentiability of the underlying law functional; their stopping
extensions require a unique optimal stopping time.
The higher-order analysis of \cite{Sauldubois2026HigherOrder} likewise assumes
smoothness of the law functional, so applying it to a value defined by
optimization requires establishing that smoothness separately.
In the BSDE approach of \cite{CompointSaulduboisTouzi2026}, the Hamiltonian is
required to be differentiable and a unique pointwise minimizer over the controls is assumed to exist.

\appendix

\section{Proof of the envelope lemma}
\label{app:compact_envelope}

\begin{proof}[Proof of Lemma~\ref{lem:compact_envelope}]
Continuity of $\Psi(0,\cdot)$ and compactness of $\mathsf K$ imply that $\mathsf K^*$ is nonempty and compact; and it is convex because  $\Psi(0,\cdot)$ is affine.
All extrema are attained by continuity and compactness.

The uniform expansion of $\Psi$  and Sion's theorem \cite[Theorem~3.4]{Sion1958}, applied to $(v,k)\mapsto\Psi(0,k)+r\langle w(k),v\rangle$ on $\mathsf U_1\times\mathsf K$, give
\begin{align}
\notag
 \max_{v\in\mathsf U_1}\min_{k\in\mathsf K}\Psi(rv,k)
 &=\max_{v\in\mathsf U_1}\min_{k\in\mathsf K}
   \left(\Psi(0,k)+r\langle w(k),v\rangle\right)+o(r)\\
 &=\min_{k\in\mathsf K}\max_{v\in\mathsf U_1}
\notag
   \left(\Psi(0,k)+r\langle w(k),v\rangle\right)+o(r)\\
 &=\min_{k\in\mathsf K}
   \left(\Psi(0,k)+r\|\operatorname{Proj}_{\mathsf U}w(k)\|\right)+o(r).
 \label{eq:abstract_linearized_v4}
\end{align}
Sion's theorem applied to $(v,k)\mapsto\langle w(k),v\rangle$ on $\mathsf U_1\times\mathsf K^*$ also gives
\[
 \max_{v\in\mathsf U_1}\min_{k\in\mathsf K^*}\langle w(k),v\rangle
 =\min_{k\in\mathsf K^*}\|\operatorname{Proj}_{\mathsf U}w(k)\|=\Gamma.
\]

Finally, we show that restricting the minimum in \eqref{eq:abstract_linearized_v4} to $\mathsf K^*$ changes its value by $o(r)$.
Let $k_r$ minimize $k\mapsto\Psi(0,k)+r\|\operatorname{Proj}_{\mathsf U}w(k)\|$ over $\mathsf K$ and set $b_r:=\|\operatorname{Proj}_{\mathsf U}w(k_r)\|$.
Then
\[
 0\le\Psi(0,k_r)-\min_{k\in\mathsf K}\Psi(0,k)\le r(\Gamma-b_r)\le r\Gamma.
\]
Hence every cluster point of $(k_r)_{r>0}$ belongs to $\mathsf K^*$.
Since $b_r\le\Gamma$ and $\Gamma$ is the minimum of the projected norm on $\mathsf K^*$, continuity and compactness imply $b_r\to\Gamma$, which proves the claim.
\end{proof}

\subsection*{Acknowledgment}
D.~Bartl and A.~Grass are grateful for support by the Austrian National Bank [Jubil\"aumsfonds, project 18983]. 
D.~Bartl is furthermore grateful for support by the Austrian Science Fund [doi: 10.55776/P34743 and 10.55776/ESP31] 
and a Presidential Young Professorship grant [`Robust statistical learning for complex data'].
B.~Acciaio is grateful for support by the Swiss National Science Foundation Grant 200021E\_232417.

\subsubsection*{AI statement}

The main results were obtained without AI assistance. 
AI support has been used to improve the presentation of the paper, and to establish the final form of Lemma~\ref{lem:optimal_horizontality_v4}.

\printbibliography

\end{document}